\documentclass[11pt]{article}
\usepackage[T1]{fontenc}
\usepackage{lmodern}
\usepackage{amsmath,amssymb,amsthm}
\newtheorem{theorem}{Theorem}[section]
\newtheorem{lemma}[theorem]{Lemma}
\newtheorem{corollary}[theorem]{Corollary}
\theoremstyle{definition}
\newtheorem*{remark}{Remark}

\numberwithin{equation}{section}
\usepackage[letterpaper,margin=1in]{geometry}
\usepackage{xcolor}
\definecolor{linkblue}{RGB}{11,95,165}
\usepackage[colorlinks=true,allcolors=black]{hyperref}
\hypersetup{pdftitle={Vector Packing and Sharp Bounds for Matrices of Bounded Rank},pdfauthor={Yair Lavi}}
\title{Vector Packing and Sharp Bounds for Matrices of Bounded Rank}
\author{Yair Lavi}
\date{14 November 2026}
\begin{document}
\maketitle
\begin{abstract}
We prove a packing theorem in real and complex normed spaces. Given a possibly infinite family of vectors $(v_j)$ whose span has finite dimension $r\ge1$, let $M$ be the supremum of the norms of its finite linear combinations with coefficients of modulus at most one. If $M$ is finite, the family splits into $r$ nonempty sets, each with sum of norms at most $M$. The same partition works for every norm on the span, using that norm's value of $M$. We also determine exactly which finite lists of nonnegative numbers can be realized as the norms of a family of capacity one in some normed space of dimension at most $k$. We also obtain sharp rank-dependent bounds for products of the moduli of the entries on generalized diagonals and the permanent of the entrywise modulus, extending the known nonnegative-matrix bounds to real and complex matrices. The packing theorem also gives sharp support and entropy bounds for doubly stochastic matrices of bounded rank.
\end{abstract}
\noindent\textbf{Keywords.} Vector packing; matrix rank; majorization; stochastic matrix;
permanent; entropy.

\noindent\textbf{2020 Mathematics Subject Classification.} Primary 46B07; Secondary 15A15, 15A45, 15B51, 52A21.

\section{Introduction and main theorem}\label{sec:introduction}

\subsection{From a bound on the sum of norms to a partition}\label{sec:from-a-bound-on-the-sum-of-norms-to-a-partition}

Let $\mathbb F\in\{\mathbb R,\mathbb C\}$, let $(v_j)_{j\in J}$ be a
labeled family in a normed space over $\mathbb F$, and put
$E=\operatorname{span}_{\mathbb F}\{v_j:j\in J\}.$ Repeated vectors may
have different labels. A sum of nonnegative numbers over an arbitrary
label set means the supremum of its finite subsums. All logarithms in this paper are natural. Define the
\emph{coefficient-sum capacity} by
\begin{equation}\label{eq:capacity}
M=M((v_j),\|\cdot\|):=
\sup_{\substack{H\subseteq J\text{ finite}\\|\alpha_j|\le1}}
\left\|\sum_{j\in H}\alpha_jv_j\right\|.
\end{equation}

This is the supremum of the norms obtainable by choosing signs or complex phases
for finitely many vectors. Indeed, on each finite set $H$, convexity in
each coefficient permits restriction to $\alpha_j\in\{-1,1\}$ over
$\mathbb R$, or to $|\alpha_j|=1$ over $\mathbb C$.
If $E^*$ denotes the space of continuous linear functionals on $E$, with
$\|\varphi\|=\sup_{\|v\|\le1}|\varphi(v)|$, duality gives
\begin{equation}\label{eq:dual-capacity}
M=\sup_{\substack{\varphi\in E^*\\\|\varphi\|\le1}}
       \sum_{j\in J}|\varphi(v_j)|.
\end{equation}

To see this, express the norm in \eqref{eq:capacity} as a supremum over $\varphi$,
interchange the suprema, and align the signs or phases of the scalars
$\varphi(v_j)$. The quantity $M$ is the weak $\ell_1$ norm of the family; we refer to it here as its capacity.
For finite families, \eqref{eq:dual-capacity} is the quantity $\mu_1$ of \cite[Section~2]{ref6}. The equality of \eqref{eq:capacity} and \eqref{eq:dual-capacity}, and the restriction to signs or unit phases, are recorded in \cite[2.2]{ref6}.

For nonnegative numbers $x_j$, the \emph{load} of a set $F$ is $\sum_{j\in F}x_j$. A packing with load bound $M$ is a partition of the labels into nonempty sets, each of load at most $M$. For a vector family, the load of a set $F$ is $\sum_{j\in F}\|v_j\|$.
For a finite family with $M>0$, its \emph{normalized norm profile} is $(\|v_j\|/M)_{j=1}^n$.

When $\dim E=r$, the classical dimension bound is
$\sum_j\|v_j\|\le rM$; its relation to absolutely summing norms is
recalled in Section~\ref{sec:dimension-bounds-signed-sums-and-coordinate-variations}. A bound on the total does not by itself say how
the vectors can be partitioned. For example, three numbers equal to $3/5$
have total $9/5<2$, but cannot be placed in two sets of load at most one:
every pair has load $6/5$. The result below shows that a family of vectors with capacity one whose span has dimension two cannot have this profile of norms. Our main theorem is the following.

\subsection{One partition for every norm}\label{sec:one-partition-for-every-norm}

\begin{theorem}[vector packing]\label{thm:packing}

Let $(v_j)_{j\in J}$ be a family in a normed space over $\mathbb F\in\{\mathbb R,\mathbb C\}$, and put $E=\operatorname{span}_{\mathbb F}\{v_j:j\in J\}$. Suppose $1\le r=\dim_{\mathbb F}E<\infty$ and the capacity $M$ defined in \eqref{eq:capacity} is finite. Then $J$ has a partition into exactly $r$ nonempty sets $F_1,\ldots,F_r$ such that
\begin{equation}\label{eq:packing}
\sum_{j\in F_a}\|v_j\|\le M\qquad(1\le a\le r).
\end{equation}

Only countably many $v_j$ are nonzero, and their norms are summable.
The partition can be chosen independently of the norm on $E$: \eqref{eq:packing}
holds for every norm on $E$, with its own capacity \eqref{eq:capacity}.

\end{theorem}

For example, the columns of a nonzero matrix admit one partition for both
$\|x\|_\infty=\max_i|x_i|$ and $\|x\|_1=\sum_i|x_i|$, computing the
capacity separately for each norm. The bound concerns the sum of the individual norms in each set, rather than the norm of their sum.

\subsection{Sharpness}\label{sec:sharpness}

Both the number of sets and the load bound $M$ are sharp. Let
$e_1,\ldots,e_r$ be the standard coordinate vectors in $\mathbb F^r$,
with $e_a$ equal to one in coordinate $a$ and zero elsewhere. In the
supremum norm, this family has capacity one, and each vector has norm
one. No two can share a set of load at most one. The zero-span case has
zero load; we exclude it from \mbox{Theorem~\ref{thm:packing}} because zero nonempty sets
cannot partition a nonempty label set.

\subsection{Consequences}\label{sec:consequences}

The packing theorem has consequences for vector norms, matrix inequalities,
and information bounds. A \emph{row-stochastic} matrix has nonnegative entries
and every row sum equal to one. A \emph{column-stochastic} matrix is defined
by the corresponding column condition; a matrix is \emph{doubly stochastic}
if both conditions hold.

\begin{itemize}
\item \textbf{Small norms and signed sums.} It bounds the smallest norm in a finite family, gives large signed sums or sums with unit phases (\mbox{Corollary~\ref{cor:signed-sums}}), and refines the classical bound on coordinate variations (Section~\ref{sec:dimension-bounds-signed-sums-and-coordinate-variations}).
\item \textbf{Rank and eigenvalue location.} Column maxima and relative diagonals give packing bounds on rank (\mbox{Corollary~\ref{cor:column-packing}} and \mbox{Theorem~\ref{thm:packing-rank}}), recover classical nonsingularity criteria, and locate eigenvalues according to their geometric multiplicity (\mbox{Corollary~\ref{cor:eigenvalue-localization}}).
\item \textbf{Attainable profiles and norm inequalities.} It characterizes the normalized norm profiles attainable as the family and space vary, and the possible stochastic column maxima (\mbox{Theorem~\ref{thm:profiles}}). It also gives sharp majorization, symmetric-function, and weighted-product bounds (\mbox{Theorem~\ref{thm:majorization}}, \mbox{Corollary~\ref{cor:symmetric-functions}}, and \mbox{Theorem~\ref{thm:weighted-products}}).
\item \textbf{Diagonal products and permanents.} It recovers the known sharp stochastic bounds, extends them to real and complex matrices (\mbox{Corollary~\ref{cor:diagonal-products}} and \mbox{Theorem~\ref{thm:permanent}}), and controls powers and partial sums of absolute diagonal products (\mbox{Corollary~\ref{cor:diagonal-majorization}}).
\item \textbf{Prescribed diagonals.} It determines the minimum absolute entrywise mass for prescribed diagonal magnitudes (\mbox{Theorem~\ref{thm:minimum-mass}}) and characterizes the attainable diagonals of row-stochastic matrices under a rank bound (\mbox{Theorem~\ref{thm:stochastic-diagonals}}).
\item \textbf{Doubly stochastic matrices.} It gives sharp bounds on entropy, support size, and entrywise power sums in the stated exponent ranges (\mbox{Theorem~\ref{thm:stochastic-bounds}}).
\item \textbf{Mutual information.} It gives bounds depending on rank and the marginals, with sharpness when one marginal is prescribed and the other may vary (\mbox{Theorem~\ref{thm:information}}).
\end{itemize}

\subsection{Relation to earlier work}\label{sec:relation-to-earlier-work}

In 2018, the author conjectured sharp rank-dependent maxima for diagonal
products and permanents of stochastic matrices \cite{ref8}. The sharp maxima and
equality cases were established in \cite{ref9} for diagonal products and in \cite{ref10}
for the permanent. Here we derive these maxima from vector packing and
extend the inequalities to real and complex matrices, with rank imposed
on the original matrix. The equality classifications remain separate
results; we do not classify complex equality cases.

\mbox{Theorem~\ref{thm:packing}} refines the classical dimension estimate recalled in
Section~\ref{sec:from-a-bound-on-the-sum-of-norms-to-a-partition} \cite[p.~33, item~(4)]{ref6}, \cite[(5)]{ref7} by controlling the whole family
through a partition. For $n$ vectors in a real normed space, the
small-norm bound in \mbox{Corollary~\ref{cor:signed-sums}} is equivalent to the signed-sum theorem
of Ambrus and Grundbacher \cite[Theorems~2 and 7]{ref1}. This consequence already
supplies the small-column step in the real-matrix proof of the permanent
bound. The full partition theorem holds over both fields, includes
infinite families of finite capacity, and chooses one partition valid
for every norm.

\subsection{Organization}\label{sec:organization}

Section~\ref{sec:proof} proves \mbox{Theorem~\ref{thm:packing}}. Sections 3 and 4 develop the partition
consequences and the majorization bounds; Sections 5 and 6 apply them
to matrix inequalities and stochastic matrices. Further comparisons
with earlier inequalities are made at their point of use.

\section{Proof of \mbox{Theorem~\ref*{thm:packing}}}\label{sec:proof}

The proof first constructs a partition and numerical weights using only
linear algebra. For a finite family, we choose a partition and scalars of modulus one to maximize the absolute determinant of the resulting $r$ set sums. Changing one phase forces the assigned coordinate
weight to be nonnegative; moving one vector to another set forces that
weight to dominate its other coordinates. The weights sum to one in each
set. A recovery identity then converts these coordinate bounds into norm
bounds, for every norm at once. Absolute summability and compactness extend
the construction to infinite families.

\subsection{A partition maximizing the determinant}\label{sec:a-partition-maximizing-the-determinant}

Start with a finite family $v_1,\ldots,v_n$ of nonzero vectors
whose span has dimension $r$.
Fix linear coordinates on $E$. For an assignment of the labels to $r$ indexed sets $F_1,\ldots,F_r$ (possibly empty) and a choice of scalars $\theta_j\in\mathbb F$ with $|\theta_j|=1$, put
\begin{equation}\label{eq:set-sums}
z_a=\sum_{j\in F_a}\theta_jv_j,
\qquad D=\det[z_1\ \cdots\ z_r].
\end{equation}

Over the reals, $|D|$ is the volume of the parallelepiped spanned by
the set sums in the chosen coordinates. We seek an assignment whose
volume cannot be increased by either of the two local changes described
below. Over the complexes, the same determinant objective supplies the
needed algebraic comparisons.

There is an assignment with $D\ne0$. Choose linearly independent vectors
$u_1,\ldots,u_r$ from the family, let $w$ be the sum of the remaining
vectors, and define
\[
D_0=\det[u_1\ u_2\ \cdots\ u_r],
\qquad D_1=\det[w\ u_2\ \cdots\ u_r].
\]

Assign $u_a$ to $F_a$ with phase one, and all remaining vectors to
$F_1$ with a common sign $\varepsilon\in\{-1,1\}$. The resulting
determinant is $D_0+\varepsilon D_1$. Since $D_0\ne0$, at least one
of these two choices is nonzero.

Allowing empty sets during the optimization, the assignments and unit
phases form a compact space. Thus $|D|$ has a positive maximum. Fix
a maximizing configuration. Its set sums form a basis, so its sets are
in fact nonempty. Write $h_a:E\to\mathbb F$ for the coordinate
functionals in this basis:
$v=\sum_{a=1}^r h_a(v)z_a$.

\subsection{Two local changes: changing a phase and moving a vector}\label{sec:two-local-changes-changing-a-phase-and-moving-a-vector}

\begin{lemma}[coordinate weights]\label{lem:coordinate-weights}

For the maximizing configuration
chosen above, $D\ne0$, and its basis coordinates satisfy
\begin{equation}\label{eq:coordinate-weights}
d_j:=\theta_jh_a(v_j)
    =\max_{1\le b\le r}|h_b(v_j)|\in[0,1]
\quad(j\in F_a),
\qquad \sum_{j\in F_a}d_j=1.
\end{equation}

\end{lemma}

\begin{proof}

By Cramer's rule,
\[
\det[z_1\ \cdots\ z_{a-1}\ v\ z_{a+1}\ \cdots\ z_r]
=h_a(v)D\qquad(v\in E,\ 1\le a\le r).
\]

Fix $j\in F_a$ and write $d=\theta_jh_a(v_j).$
First change only its phase, from $\theta_j$ to $u\theta_j$ with
$|u|=1$. Column $a$ in \eqref{eq:set-sums} becomes
$z_a+(u-1)\theta_jv_j$. By multilinearity, the changed determinant
$D'$ satisfies
\begin{equation}\label{eq:phase-variation}
\frac{D'}D=1+(u-1)\theta_jh_a(v_j)=1-d+ud.
\end{equation}

Over $\mathbb R$, the sign flip $u=-1$ and maximality give
$|1-2d|\le1$, hence $d\in[0,1]$. Over $\mathbb C$, the largest
modulus of \eqref{eq:phase-variation} over the unit circle is $|1-d|+|d|$, so this sum is
at most one. Its reverse inequality follows from $(1-d)+d=1$.
Equality in the triangle inequality forces $d$ to be real and in
$[0,1]$, including the endpoints.

Next move $j$ from $F_a$ to $F_b$, $b\ne a$, with a new unit phase
$\eta$. Columns $a,b$ become $z_a-\theta_jv_j$ and $z_b+\eta v_j$.
Expanding both columns, the term containing $v_j$ twice vanishes.
The remaining terms give
\begin{equation}\label{eq:move-variation}
\frac{D'}D=1-\theta_jh_a(v_j)+\eta h_b(v_j)
          =1-d+\eta h_b(v_j).
\end{equation}

The move is allowed even if it empties $F_a$: the resulting determinant is zero, as \eqref{eq:move-variation} also predicts. This covers singleton sets.

Since $1-d\ge0$, choose $\eta$ so that
$\eta h_b(v_j)=|h_b(v_j)|$. Maximality gives
$1-d+|h_b(v_j)|\le1$. Thus $|h_b(v_j)|\le d$ for $b\ne a$,
while $|h_a(v_j)|=d$. Finally,
$\sum_{j\in F_a}d_j=h_a(z_a)=1$.
\end{proof}

\begin{remark}

A global maximum is sufficient but not necessary. A configuration
with $D\ne0$ has the same coordinate properties if $|D|$ cannot be
increased by changing one phase or moving one label with any new unit
phase. The hypothesis $D\ne0$ is essential to this assertion.

\end{remark}

\subsection{From coordinate weights to bounds for every norm}\label{sec:from-coordinate-weights-to-bounds-for-every-norm}

The purpose of the weights is to express each vector as a coefficient
sum of the whole family, with all coefficients controlled by one number.

\begin{lemma}[finite packing]\label{lem:finite-packing}

For a finite family satisfying the
hypotheses of \mbox{Theorem~\ref{thm:packing}}, one partition satisfies \eqref{eq:packing} for every norm
on $E$, using that norm's own capacity.

\end{lemma}

\begin{proof}

Remove the zero vectors, which does not change the capacity,
and apply the preceding construction to the label set $J_+$ of the
nonzero vectors.
For $\ell\in J_+$, let $a(\ell)$ be its assigned set index.
Expansion in the basis $z_b$ and substitution of the set sums give the recovery identity
\begin{equation}\label{eq:recovery}
v_j=\sum_bh_b(v_j)z_b
   =\sum_{\ell\in J_+}\theta_\ell h_{a(\ell)}(v_j)v_\ell.
\end{equation}

Every coefficient in the last sum has modulus at most $d_j$.
Since $v_j\ne0$, \eqref{eq:coordinate-weights} gives $d_j>0$. Divide \eqref{eq:recovery} by $d_j$;
the coefficients now have modulus at most one. Definition \eqref{eq:capacity} gives
$\|v_j\|\le Md_j$. Summing over $F_a$ and using
$\sum_{j\in F_a}d_j=1$ proves \eqref{eq:packing}.

The assignment, phases, and weights depend only on the vectors and the
fixed coordinates. The same identity therefore proves the inequality for
every norm on $E$. Assign the zero labels to any of the $r$ nonempty
sets, with weight zero.
\end{proof}

The recovery identity also gives a useful statement involving no norm:
for every $\varphi\in E^*$,
\begin{equation}\label{eq:functional-domination}
|\varphi(v_j)|\le d_j\sum_\ell|\varphi(v_\ell)|.
\end{equation}

This follows by applying $\varphi$ to \eqref{eq:recovery} and using the triangle
inequality. It explains why the weights can serve all norms at once.

\begin{remark}[Lewis's variational method]

In the real case this determinant maximization is an instance of Lewis's variational method \cite{ref11}; see also Pisier \cite[\mbox{Theorem~3.1}]{ref16} for the formulation using an arbitrary norm.
For any norm $\alpha$ on the real $r\times r$ matrices, a maximizer
$Z$ of $|\det U|$ over $\alpha(U)\le1$ is invertible and satisfies
$\alpha(Z)=1$ and
\[
|\operatorname{tr}(Z^{-1}U)|\le r\alpha(U)
\qquad\text{for every }U,
\]
with equality at $U=Z$. This follows by differentiating the determinant
along line segments in the unit ball, then using symmetry and homogeneity. For our family,
let $V=[v_1\ \cdots\ v_n]$ in the fixed coordinates and give
$r\times r$ matrices $U$ the quotient norm
$\alpha(U)=\min_{VX=U}\max_j\|\operatorname{row}_jX\|_1$,
where $X$ is $n\times r$. The determinant of $VX$ is affine in each
row of $X$: terms involving that row twice have two proportional columns
and vanish. A maximum of its absolute value on
$\max_j\|\operatorname{row}_jX\|_1\le1$ therefore occurs with every
row a signed coordinate vector. Those rows give precisely the signed
partitions in \eqref{eq:set-sums}. The direct proof above also covers complex phases.

\end{remark}

\subsection{Infinite families}\label{sec:infinite-families}

To repeat the determinant argument, we first need the set sums to converge
uniformly over all assignments and phases. Finite dimension supplies this
through absolute summability.

\begin{lemma}[absolute summability]\label{lem:summability}

Under the hypotheses of \mbox{Theorem~\ref{thm:packing}},
only countably many $v_j$ are nonzero and $\sum_j\|v_j\|<\infty$.

\end{lemma}

\begin{proof}

Choose a basis $u_1,\ldots,u_r$ of $E$ and its coordinate
functionals $g_1,\ldots,g_r$. These are continuous in finite dimension.
For each $b$ and finite $H\subseteq J$, choose coefficients in \eqref{eq:capacity}
aligning the scalars $g_b(v_j)$. It follows that
\begin{equation}\label{eq:summability}
\sum_{j\in H}|g_b(v_j)|\le M\|g_b\|,
\qquad
\sum_{j\in J}\|v_j\|
\le M\sum_{b=1}^r\|u_b\|\|g_b\|<\infty.
\end{equation}

The second inequality uses $v_j=\sum_b g_b(v_j)u_b$ and the triangle
inequality, then takes finite subsums. For each positive integer $N$,
only finitely many vectors have norm at least $1/N$. The union of these
finite sets contains every nonzero label.
\end{proof}

\begin{proof}[\normalfont\bfseries Proof of \mbox{Theorem~\ref*{thm:packing}}]

\mbox{Lemma~\ref{lem:finite-packing}} proves the finite case. In general,
$J_+=\{j:v_j\ne0\}$ is countable by \mbox{Lemma~\ref{lem:summability}}. Define $z_a,D$ by
\eqref{eq:set-sums} for every assignment of $J_+$ to $r$ indexed sets and every
choice of unit phases. The sums converge absolutely. After enumerating
$J_+$, their tails are bounded uniformly over all assignments and phases
by the tail of $\sum_j\|v_j\|$. Thus the set sums, and hence the
determinant, are continuous on the compact product of the finite
assignment spaces and the phase circles (sign choices over $\mathbb R$).

The construction in Section~\ref{sec:a-partition-maximizing-the-determinant} applies with $w$ equal to the absolutely
convergent sum of the remaining vectors. It again gives $D_0\pm D_1$
with $D_0\ne0$. Consequently $|D|$ has a positive maximum.
At a maximizer, the one-label phase and move arguments give \eqref{eq:coordinate-weights},
including $\sum_{j\in F_a}d_j=1$; continuity of $h_a$ justifies
applying it to the convergent set sum.

The recovery identity \eqref{eq:recovery} converges absolutely. For fixed $j$, every
finite partial sum on its right has norm at most $Md_j$ by \eqref{eq:capacity}.
Passing to the limit yields $\|v_j\|\le Md_j$, and summing over
each $F_a$ proves \eqref{eq:packing}. Zero labels can again be assigned arbitrarily
with weight zero. The sets remain nonempty because $D\ne0$.

For any other norm $\|\cdot\|'$ on $E,$ norm equivalence gives
$\|x\|'\le C\|x\|$ for all $x\in E$ and some finite constant $C$.
Its capacity satisfies $M'\le CM<\infty$, and the same sums converge
in that norm. The partition and weights therefore give \eqref{eq:packing} with each
norm's own capacity. Equation \eqref{eq:functional-domination} also extends by absolute convergence.
\end{proof}

\section{Classical inequalities and their partition refinements}\label{sec:classical-inequalities}

\subsection{Dimension bounds, signed sums, and coordinate variations}\label{sec:dimension-bounds-signed-sums-and-coordinate-variations}

Summing \eqref{eq:packing} gives $\sum_j\|v_j\|\le rM$. For a finite-dimensional
normed space $E$, define
\begin{equation}\label{eq:summing-norm}
\pi_1(\mathrm{id}_E)=
\sup_{\substack{\text{finite families }(v_j)\subset E\\M((v_j))>0}}
\frac{\sum_j\|v_j\|}{M((v_j))}.
\end{equation}

This is the absolutely summing norm of the identity.
Since the span of each family in \eqref{eq:summing-norm} has dimension at most $\dim E$, the preceding bound yields $\pi_1(\mathrm{id}_E)\le\dim E$.
This estimate is classical: Kadets--Snobar \cite[(5)]{ref7} give an equivalent formulation over the reals, and Jameson \cite[p.~33, item~(4)]{ref6} gives the estimate over both fields. \mbox{Theorem~\ref{thm:packing}} adds a partition controlling the
individual loads.

\begin{corollary}[small norms and large signed sums]\label{cor:signed-sums}

Let $v_1,\ldots,v_n$
be vectors in a normed space over $\mathbb F$, whose span has dimension
$r\ge1$, and let $M$ be their capacity. Then
\[
\min_{1\le j\le n}\|v_j\|\le\frac{M}{\lceil n/r\rceil}.
\]

In particular, for $n$ unit vectors, some signed sum of all $n$ vectors
has norm at least $\lceil n/r\rceil$ over $\mathbb R$; over $\mathbb C$,
the same conclusion holds with unit phases in place of signs.

\end{corollary}

\begin{proof}

By \mbox{Theorem~\ref{thm:packing}}, one packing set contains at least
$\lceil n/r\rceil$ labels and has load at most $M$. Its smallest norm
is therefore at most $M/\lceil n/r\rceil$. For unit vectors this gives
$M\ge\lceil n/r\rceil$, and the capacity of a finite family is attained
by signs or unit phases.
\end{proof}

The real bound is the sharp bound of Ambrus and Grundbacher
\cite[\mbox{Theorem~2}]{ref1}, applied to the unit ball in the real span of the vectors. Repeating each coordinate vector as evenly as possible
in the supremum norm shows sharpness over both fields.

For $n$ vectors in a real normed space, the small-norm bound in \mbox{Corollary~\ref{cor:signed-sums}} also follows by scaling from \cite[\mbox{Theorem~7}]{ref1}, applied in their span with the dual unit ball of the restricted norm.

For a nonzero finite-dimensional subspace $L\subseteq\ell_1(J)$,
where $\ell_1(J)$ consists of scalar families with finite sum of
absolute values, define its \emph{coordinate variations} by
\begin{equation}\label{eq:coordinate-variations}
\kappa_j(L)=\sup_{\substack{x\in L\\x\ne0}}
\frac{|x_j|}{\sum_\ell|x_\ell|}.
\end{equation}

For $L\subseteq\mathbb R^n$ or $L\subseteq\mathbb C^n$, Hoffman \cite[(1.1), (1.2), (4.1)]{ref5} obtained the sharp bound $\sum_j\kappa_j(L)\le\dim L$ from the Fan--Hoffman rank inequality. \mbox{Theorem~\ref{thm:packing}} refines this bound by partitioning the coordinate labels into $\dim L$ sets, each satisfying $\sum_{j\in F_a}\kappa_j(L)\le1$. This refinement holds over both fields and for arbitrary $J$. Indeed, regard the coordinate functionals $v_j(x)=x_j$ as vectors in the
dual of $(L,\|\cdot\|_1)$. They span $L^*$, since their common
annihilator in $L$ is zero. Their norms are $\kappa_j(L)$, and their
capacity is one by phase alignment and the identity
$\|x\|_1=\sum_j|x_j|$. \mbox{Theorem~\ref{thm:packing}} therefore partitions the coordinate
labels into $\dim L$ nonempty sets, each satisfying
\[
\sum_{j\in F_a}\kappa_j(L)\le1.
\]

\subsection{Absolute column maxima and rank from relative diagonals}\label{sec:absolute-column-maxima-and-rank-from-relative-diagonals}

For a nonzero $m\times n$ matrix $A$ over $\mathbb F$, define its \emph{absolute column maxima} $p_j(A)$ and its largest absolute row sum $R(A)$ by
\begin{equation}\label{eq:column-maxima}
p_j(A)=\max_i|a_{ij}|,
\qquad R(A)=\max_i\sum_j|a_{ij}|.
\end{equation}

Its columns $Ae_j$, in the supremum norm on $\mathbb F^m$, have
norms $p_j(A)$, and their span has dimension $\operatorname{rank}_{\mathbb F}A$.
Their capacity is $R(A)$: the triangle inequality gives the upper
bound, and aligning the entries of a row attaining $R(A)$ gives equality.

\begin{corollary}[absolute column maxima]\label{cor:column-packing}

If $r=\operatorname{rank}A>0$,
the column labels partition into $r$ nonempty sets with
\begin{equation}\label{eq:column-packing}
\sum_{j\in F_a}p_j(A)\le R(A)\qquad(1\le a\le r).
\end{equation}

Here $r$ is the rank of $A$ itself, even when the entrywise modulus matrix $|A|=(|a_{ij}|)$ has greater rank.

\end{corollary}

\begin{proof}

Apply \mbox{Theorem~\ref{thm:packing}} to the columns of $A$ in the supremum norm.
\end{proof}

To state a rank consequence, define the \emph{packing number} $P(x)$ of
$x\in[0,1]^n$ as the least number of sets into which its positive
coordinates can be partitioned, each set having sum at most one.
Set $P(0)=0$. Equivalently, $P(x)$ is the minimum number of bins of capacity one needed to pack items whose sizes are the positive coordinates of $x$, as in the classical bin packing problem. Zero coordinates can be adjoined to any existing set;
for $k\ge1$, $P(x)\le k$ is equivalent to a partition of all $n$
labels into at most $k$ nonempty sets of load at most one. The convention
at zero lets us include zero matrices in the following statement.

For an $n\times n$ matrix $A=(a_{ij})$, a \emph{generalized diagonal}
consists of the positions $(i,\sigma(i))$, where $\sigma$ is a permutation
of $[n]=\{1,\ldots,n\}$. Its product is $\prod_i a_{i,\sigma(i)}$.
Write $S_n$ for the set of all permutations of $[n]$.

For a square matrix, write
$\rho_i=\sum_j|a_{ij}|$ and $\gamma_j=\sum_i|a_{ij}|$ for its
absolute row and column sums. For a permutation $\sigma$, define the
two \emph{relative diagonals} by
\begin{equation}\label{eq:relative-diagonals}
t_i=\frac{|a_{i,\sigma(i)}|}{\rho_i},
\qquad t'_i=\frac{|a_{i,\sigma(i)}|}{\gamma_{\sigma(i)}},
\end{equation}
with either ratio defined to be zero when its denominator is zero.

\begin{theorem}[packing rank bound]\label{thm:packing-rank}

For every real or complex $n\times n$ matrix $A$ and every permutation $\sigma$ of $\{1,\ldots,n\}$, the relative diagonals $t,t'$ defined in \eqref{eq:relative-diagonals} satisfy
\begin{equation}\label{eq:packing-rank}
\operatorname{rank}A\ge\max\{P(t),P(t')\}.
\end{equation}

\end{theorem}

\begin{proof}

The zero matrix is immediate. Otherwise divide each nonzero
row by its positive absolute sum, leaving zero rows unchanged. This is
invertible diagonal row scaling, so rank is preserved, and the resulting
matrix has $R=1$. Its absolute column maxima dominate $t$, after relabeling
column $\sigma(i)$ by $i$. \mbox{Corollary~\ref{cor:column-packing}} packs these maxima, hence also
the relative diagonal, into $\operatorname{rank}A$ sets. Apply the
same reasoning to the transpose, with permutation $\sigma^{-1}$, for
$t'$.
\end{proof}

\subsection{Fan--Hoffman, L\'{e}vy--Desplanques, and Ostrowski}\label{sec:fan-hoffman-l-vy-desplanques-and-ostrowski}

Since a partition into $r$ sets of load at most one has total load at most
$r$, \eqref{eq:packing-rank} contains the Fan--Hoffman inequality
\cite[\mbox{Theorem~1.3}]{ref4}
\begin{equation}\label{eq:fan-hoffman}
\operatorname{rank}A\ge
\sum_{i:\rho_i>0}\frac{|a_{ii}|}{\rho_i}.
\end{equation}

The bound $\sum_jp_j(A)\le rR(A)$ on the sum of absolute column maxima follows already from
this classical inequality. Choose a row attaining each absolute column maximum,
and form an $n\times n$ matrix $B$ whose $j$th row is the row chosen
for column $j$, allowing repetitions. Then $|b_{jj}|=p_j(A)$,
$\operatorname{rank}B\le r$, and its absolute row sums
$s_j\le R(A)$. Fan--Hoffman gives
$\sum_{s_j>0}p_j(A)/s_j\le r$; a zero $s_j$ has $p_j(A)=0$.
This proves the bound on the sum of absolute column maxima. Its stochastic form also appears,
after transposition, in Riazanov and Vyalyi \cite[\mbox{Theorem~4.3}]{ref17}.

For nonsingularity, assume $n\ge2$ and write
$R_i=\sum_{j\ne i}|a_{ij}|$ for the off-diagonal row sum.
If $|a_{ii}|>R_i$ for every $i$, then every relative diagonal entry
is greater than $1/2$. No two can share a set of load at most one, so \eqref{eq:packing-rank}
gives rank $n$. This is the L\'{e}vy--Desplanques strict diagonal-dominance
criterion.

Ostrowski's pairwise criterion \cite[Zusatz zu Satz~VI, p.~77]{ref14}, \cite[Satz~II with $\alpha=1$]{ref15} is recovered in the same
way. When $\rho_i,\rho_j>0$, direct cross-multiplication gives
\begin{equation}\label{eq:pairwise-criterion}
t_i+t_j\le1
\quad\Longleftrightarrow\quad
|a_{ii}|\,|a_{jj}|\le R_iR_j.
\end{equation}

Thus $|a_{ii}|\,|a_{jj}|>R_iR_j$ for every $i\ne j$ rules out
every shared set and forces nonsingularity. The strict hypothesis itself
rules out zero rows. For a row-stochastic matrix, $R_i=1-a_{ii}$,
so Ostrowski's condition is precisely $a_{ii}+a_{jj}>1$ for all pairs.
Every singular row-stochastic matrix therefore has two diagonal entries
whose sum is at most one.

Ostrowski's criterion implies that among any $r+1$ columns of a rank-$r$ row-stochastic matrix, two column maxima have sum at most one. Choose a row attaining the maximum for each. If two
chosen rows coincide, the two maxima sum to at most one. Otherwise their
square submatrix is singular. Its off-diagonal row sums are at most
$1-p_j$, so the contrapositive of Ostrowski's criterion gives
$p_i p_j\le(1-p_i)(1-p_j)$, hence $p_i+p_j\le1$, for some pair.
\mbox{Corollary~\ref{cor:column-packing}} retains more information: it gives one partition of all
column labels, with a load bound for every set.

Write $c^{[m]}$ for $m$ repetitions of $c$. For an example of the
additional information in the partition, take five relative diagonal
entries all equal to $2/5$. Their sum is two, and every pair has sum at most one. A set can nevertheless hold at most two of them, so
$P((2/5)^{[5]})=3$ and \eqref{eq:packing-rank} forces rank at least three. This bound is attained by the row-stochastic matrix
\begin{equation}\label{eq:rank-three-example}
\begin{pmatrix}
2/5&2/5&1/5&0&0\\
2/5&2/5&1/5&0&0\\
1/5&0&2/5&2/5&0\\
1/5&0&2/5&2/5&0\\
3/5&0&0&0&2/5
\end{pmatrix}.
\end{equation}

It has only three distinct rows, so its rank is at most three; the
relative-diagonal packing bound gives the reverse inequality.

\subsection{Eigenvalue location and geometric multiplicity}\label{sec:eigenvalue-location-and-geometric-multiplicity}

For a complex $n\times n$ matrix $A=(a_{ij})$ and $z\in\mathbb C$, set
\begin{equation}\label{eq:spectral-ratios}
t_i(z)=\frac{|a_{ii}-z|}{|a_{ii}-z|+R_i},
\end{equation}
with value zero when the denominator vanishes. The \emph{geometric
multiplicity} of an eigenvalue $\lambda$ is
$\mu=\dim\ker(A-\lambda I)$, where $I$ is the identity matrix.

\begin{corollary}[eigenvalue localization]\label{cor:eigenvalue-localization}

Let $A=(a_{ij})\in\mathbb C^{n\times n}$, and let $\lambda$ be an eigenvalue of $A$ with geometric multiplicity $\mu=\dim\ker(A-\lambda I)$. With $t(\lambda)$ defined by \eqref{eq:spectral-ratios}, we have
\begin{equation}\label{eq:multiplicity-packing}
P(t(\lambda))\le n-\mu.
\end{equation}

The same conclusion holds with off-diagonal column sums in place of
$R_i$. If $\mu<n$, put $h=\lceil n/(n-\mu)\rceil\ge2$. There is an $h$-element set $S\subseteq[n]$ such that
\begin{equation}\label{eq:multiplicity-discs}
\sum_{i\in S}t_i(\lambda)\le1,
\qquad
|\lambda-a_{ii}|\le\frac{R_i}{h-1}\quad\text{for some }i\in S.
\end{equation}

\end{corollary}

\begin{proof}

Apply \mbox{Theorem~\ref{thm:packing-rank}} to $A-\lambda I$, whose rank is $n-\mu$.
If this rank is positive, \eqref{eq:multiplicity-packing} permits a partition of all $n$ labels
into at most $n-\mu$ nonempty sets, including when all relative entries
are zero. Some set contains at least $h$ labels. Any $h$ of them give
the first inequality in \eqref{eq:multiplicity-discs}, and one has $t_i(\lambda)\le1/h$.
Cross-multiplication gives the second inequality; it also holds if the
denominator in \eqref{eq:spectral-ratios} is zero. If $\mu=n$, then $A=\lambda I$ and
\eqref{eq:multiplicity-packing} reads $P(0)=0$; no value of $h$ is needed.
\end{proof}

In particular, at most $n-\mu$ of the numbers $t_i(\lambda)$ exceed
$1/2$, since no two such numbers can lie in one packing set. Thus
$\lambda$ lies in at least $\mu$ Gershgorin discs. This recovers the
theorem of Taussky and Stein \cite[p.~119]{ref4}.

More generally, for every integer $m\ge2$, each packing set contains
at most $m-1$ entries exceeding $1/m$. Consequently,
\[
\big|\{i:|\lambda-a_{ii}|\le R_i/(m-1)\}\big|
\ge n-(m-1)(n-\mu).
\]
For $\mu<n$, taking $m=h$ gives at least $n-(h-1)(n-\mu)\ge1$
indices satisfying the disc bound in \eqref{eq:multiplicity-discs}.

For $n\ge2$, this recovers Brauer's ovals of Cassini \cite[p.~21]{ref2}, \cite[Satz~V with $\alpha=1$]{ref15}:
every eigenvalue satisfies
$|\lambda-a_{ii}|\,|\lambda-a_{jj}|\le R_iR_j$ for some $i\ne j$.
If $A-\lambda I\ne0$, two labels share a packing set, and \eqref{eq:pairwise-criterion}
applies. A zero denominator gives the same inequality directly; if
$A=\lambda I$, it is immediate.

Summing all loads in \eqref{eq:multiplicity-packing} gives
$\sum_i t_i(\lambda)\le n-\mu$, the Fan--Hoffman rank bound
\cite[\mbox{Theorem~1.3}]{ref4} applied to $A-\lambda I$.

For $1\le\mu<n$, Fan--Hoffman \cite[\mbox{Theorem~1.7}]{ref4} gives $|\lambda-a_{ii}|\le\beta_iR_i$ for some $i$, whenever the positive parameters $\beta_1,\ldots,\beta_n$ satisfy $\sum_{i=1}^{n}(1+\beta_i)^{-1}\le\mu$. Taking $\beta_i=(n-\mu)/\mu$ for every $i$ makes this sum equal to $\mu$ and gives the common radius factor $(n-\mu)/\mu$. The disc bound in \eqref{eq:multiplicity-discs} improves this equal-parameter specialization, since
\[
\frac1{h-1}\le\frac{n-\mu}{\mu},
\qquad h=\left\lceil\frac{n}{n-\mu}\right\rceil.
\]
Equality holds exactly when $n-\mu$ divides $n$. When $\mu\le n/2$,
we have $h=2$, and the disc bound reduces to the usual Gershgorin inclusion.

Geometric multiplicity cannot be replaced by algebraic multiplicity,
the multiplicity as a root of the characteristic polynomial. For
\[
A=\begin{pmatrix}1&1\\-1&-1\end{pmatrix},
\]
zero has algebraic
multiplicity two but geometric multiplicity one, and
$t(0)=(1/2,1/2)$ has packing number one.
Replacing geometric multiplicity by algebraic multiplicity in \eqref{eq:multiplicity-packing} would give $P(t(0))\le2-2=0$, whereas $P(t(0))=1$.

\section{Attainable profiles and sharp majorization bounds}\label{sec:profiles}

The partition is the exact constraint on finite normalized norm profiles
when the normed space is allowed to vary. A simpler majorization bound
then gives sharp answers for a broad class of symmetric functions. We
separate these two statements because the majorization inequalities alone
do not characterize which profiles are possible.

\subsection{Exact norm and column-maximum profiles}\label{sec:exact-norm-and-column-maximum-profiles}

\begin{theorem}[attainable profiles]\label{thm:profiles}

Let $n,k$ be integers with
$1\le k\le n$, and let $x\in[0,1]^n$. The following are equivalent:

\begin{enumerate}
\item $x_j=\|v_j\|/M$ for a family $v_1,\ldots,v_n$ of capacity
$M>0$ whose span has dimension at most $k$ in some normed space over
$\mathbb F$.
\item $x$ is the vector of column maxima of an $n\times n$ row-stochastic
matrix of rank at most $k$.
\item $\sum_jx_j\ge1$ and $P(x)\le k$.
\end{enumerate}

The stochastic realization can be chosen of rank exactly $P(x)$.
A vector realization exists in $\mathbb F^k$ with the supremum norm.

\end{theorem}

\begin{proof}

For 1 implies 3, \mbox{Theorem~\ref{thm:packing}} gives $P(x)\le k$, while
the triangle inequality gives $M\le\sum_j\|v_j\|$. For 2 implies 1,
use the matrix columns in the supremum norm; their capacity is one.

For 3 implies 2, take a packing into $r=P(x)$ nonempty sets
$F_1,\ldots,F_r$, assigning zero labels to these sets as necessary.
Here $r\ge1$ because $\sum_jx_j\ge1$. For each $a$,
construct a probability row $w^{(a)}$ by setting $w^{(a)}_j=x_j$
on $F_a$ and distributing its remaining mass outside $F_a$, with
$0\le w^{(a)}_j\le x_j$. This is possible because
\begin{equation}\label{eq:outside-mass}
\sum_{j\notin F_a}x_j\ge1-\sum_{j\in F_a}x_j.
\end{equation}

For completeness, the deficit can be assigned to the outside coordinates
one at a time up to their upper bounds $x_j$; \eqref{eq:outside-mass} ensures that it is
exhausted. Set row $i$ of $A$ equal to $w^{(a)}$ whenever $i\in F_a$.
There are at most $r$ distinct rows, so $\operatorname{rank}A\le r$.
Every entry in column $j$ is at most $x_j$, and the rows of its own
set attain $x_j$. Thus the column maxima are exactly $x$.
\mbox{Corollary~\ref{cor:column-packing}} gives the reverse rank bound $\operatorname{rank}A\ge P(x)=r$.
Retaining one representative row per set realizes the same column norms
and capacity in $\mathbb F^r$; append zero coordinates to embed in
$\mathbb F^k$.
\end{proof}

\subsection{The balanced reciprocal profile}\label{sec:the-balanced-reciprocal-profile}

Write $n=qk+s$, where $q\ge1$ and $0\le s<k$. The \emph{balanced
reciprocal profile} is
\begin{equation}\label{eq:balanced-profile}
b_{n,k}=
\big((1/q)^{[q(k-s)]},(1/(q+1))^{[(q+1)s]}\big).
\end{equation}

It has $n$ coordinates and total $k$. To obtain it, choose $k$ set
sizes differing by at most one, and give each coordinate in a set of
size $t$ the value $1/t$.

We use the following conventions for majorization. Write $x^\downarrow$
and $x^\uparrow$ for the coordinates of $x$ in decreasing and increasing
order. For vectors of the same length, $u\prec y$ means
$\sum_{j=1}^{\ell}u_j^\downarrow\le\sum_{j=1}^{\ell}y_j^\downarrow$
for every $\ell$, with equality for the full sum. A function $F$ is
\emph{Schur-concave} if $u\prec y$ implies $F(u)\ge F(y)$, and
\emph{Schur-convex} if the inequality is reversed. These conditions in
particular make the function invariant under coordinate permutations.
Coordinatewise monotonicity is a separate condition.

\begin{theorem}[sharp majorization bounds]\label{thm:majorization}

Let $n,k$ be integers with $1\le k\le n$, and write $n=qk+s$, where $0\le s<k$. If $x\in[0,1]^n$ and $P(x)\le k$, then, for every integer $1\le\ell\le n$,
\begin{equation}\label{eq:partial-sums}
\sum_{j=1}^{\ell}x_j^\uparrow\le
\sum_{j=1}^{\ell}(b_{n,k})_j^\uparrow
=\begin{cases}
\ell/(q+1),&\ell\le(q+1)s,\\
s+(\ell-(q+1)s)/q,&\ell\ge(q+1)s.
\end{cases}
\end{equation}

Consequently, for every coordinatewise nondecreasing Schur-concave
function $F$ on $[0,\infty)^n$,
\begin{equation}\label{eq:schur-concave-bound}
F(x)\le F(b_{n,k}).
\end{equation}

For every coordinatewise nonincreasing Schur-convex function $G$ on
the same domain, $G(x)\ge G(b_{n,k})$.
If every coordinate of $x$ is positive, the conclusions for $F$ and $G$
also hold for functions defined only on $(0,\infty)^n$, under the same
respective monotonicity and Schur-concavity or Schur-convexity assumptions.
All these bounds are attained at $x=b_{n,k}$. This profile is realizable
both as a normalized norm profile and as the vector of column maxima
of a doubly stochastic matrix of rank $k$.

\end{theorem}

\begin{proof}

There are three steps: increase each set's load to one, average its
coordinates, and balance the set sizes. Start with a packing of all
labels into at most $k$ nonempty sets and split sets until there are
exactly $k$; this is possible because $k\le n$. The same construction applies when $x=0$. Let these sets be $F_1,\ldots,F_k$, put $n_a=|F_a|$, and write $\mathbf n=(n_1,\ldots,n_k)$. Increase coordinates
within each set until its sum is one, giving $y\ge x$. Averaging
within each set gives
\begin{equation}\label{eq:averaged-profile}
u(\mathbf n)=\big((1/n_1)^{[n_1]},\ldots,(1/n_k)^{[n_k]}\big)\prec y.
\end{equation}

This majorization follows, for example, by averaging all permutations
within each set: for every $\ell$, the sum of the $\ell$ largest
coordinates is a convex function and cannot increase under this averaging.

Next we prove $b_{n,k}\prec u(\mathbf n)$. Suppose two set sizes are
$p,t$, with $t\ge p+2$, and replace them by $p+1,t-1$. In the affected
$p+t$ coordinates, the old decreasing partial sum exceeds the new one by
$\ell/p-\ell/(p+1)\ge0$ for $\ell\le p$. For $p+1\le\ell\le p+t$,
the difference is
\begin{equation}\label{eq:balancing-difference}
\left(1+\frac{\ell-p}{t}\right)
-\left(1+\frac{\ell-p-1}{t-1}\right)
=\frac{p+t-\ell}{t(t-1)}\ge0.
\end{equation}

The total sums agree. Adjoining unchanged coordinates preserves
majorization: the largest-$\ell$ sum of a concatenation is the maximum
over all ways of taking a prefix from each part. Repeating this size
balancing terminates, since it decreases $\sum_a n_a^2$, and yields
$b_{n,k}\prec u(\mathbf n)$.

Monotonicity and Schur-concavity now give
\begin{equation}\label{eq:majorization-chain}
F(x)\le F(y)\le F(u(\mathbf n))\le F(b_{n,k}).
\end{equation}

This proves \eqref{eq:schur-concave-bound}. Taking $F$ to be the sum of the $\ell$ smallest coordinates gives \eqref{eq:partial-sums}, with the displayed value computed from \eqref{eq:balanced-profile}. Conversely, \eqref{eq:partial-sums} implies \eqref{eq:schur-concave-bound} by the standard weak-majorization characterization \cite[3.A.8]{ref13}.
Taking $F=-G$ proves the dual statement. When $x$ is strictly positive,
every vector in the fill, average, and balance argument is strictly
positive, proving this extension. Finally, take $n_a$ copies
of $e_a/n_a$ for each balanced size in the supremum norm. Their
capacity is one and their profile is $b_{n,k}$. The stochastic realization is the matrix $B_{n,k}$ defined in \eqref{eq:balanced-matrix}.
\end{proof}

Define $J_t$ to be the $t\times t$ matrix all of whose entries are
$1/t$, and write $\oplus$ for block diagonal direct sum. The matrix
\begin{equation}\label{eq:balanced-matrix}
B_{n,k}=J_q^{\oplus(k-s)}\oplus J_{q+1}^{\oplus s}
\end{equation}
is doubly stochastic and has rank $k$. Its column maxima and its entries on the main diagonal both form the vector $b_{n,k}$. This matrix attains equality in many of the inequalities below.

The converse of \mbox{Theorem~\ref{thm:majorization}} fails: the inequalities \eqref{eq:partial-sums} do not imply $P(x)\le k$. For $n=6,k=3$, the
vector $x=((3/5)^{[5]},0)$ satisfies all of \eqref{eq:partial-sums} against
$b_{6,3}=((1/2)^{[6]})$: its smallest-$\ell$ sum is
$3(\ell-1)/5\le\ell/2$ for $1\le\ell\le6$. But its five positive
coordinates require five sets. Thus \mbox{Theorem~\ref{thm:profiles}} contains information
that \eqref{eq:partial-sums} alone does not retain.

Coordinatewise monotonicity in \mbox{Theorem~\ref{thm:majorization}} is essential when totals may
differ. The Schur-concave function $-\sum_jx_j\log x_j$, with
$0\log0=0$, has value $\log3$ at the rank-one profile
$(1/3,1/3,1/3)$, exceeding its value $\log2$ at $b_{3,2}$.

\subsection{Products and symmetric functions of vector norms}\label{sec:products-and-symmetric-functions-of-vector-norms}

For $x\in[0,\infty)^n$, the $m$th \emph{elementary symmetric function}
is $e_m(x)=\sum_{|S|=m}\prod_{j\in S}x_j$, for $1\le m\le n$;
set $e_0(x)=1$. Let $[z^m]f(z)$ denote the coefficient of $z^m$ in
a polynomial. Define
\begin{equation}\label{eq:profile-constants}
\begin{aligned}
D_{n,k}&=q^{-q(k-s)}(q+1)^{-(q+1)s},\\
E_m(n,k)&=[z^m](1+z/q)^{q(k-s)}
                    (1+z/(q+1))^{(q+1)s},\\
N_{n,k}&=(k-s)q^2+s(q+1)^2.
\end{aligned}
\end{equation}

For $b=b_{n,k}$, these constants are the product of its coordinates,
its $m$th elementary symmetric function, and the sum of its reciprocals:
\[
D_{n,k}=\prod_{j=1}^n b_j,\qquad
E_m(n,k)=e_m(b),\qquad
N_{n,k}=\sum_{j=1}^n\frac1{b_j}.
\]

\begin{corollary}[products and symmetric functions]\label{cor:symmetric-functions}

Let $n,k$ be integers with $1\le k\le n$, and let $v_1,\ldots,v_n$ be vectors in a real or complex normed space. Suppose $1\le\dim\operatorname{span}\{v_1,\ldots,v_n\}\le k$, and let $M$ be their capacity. With $x_j=\|v_j\|/M$, we have
\begin{equation}\label{eq:symmetric-function-bounds}
\begin{aligned}
\prod_j\|v_j\|&\le M^nD_{n,k},\\
e_m(\|v_1\|,\ldots,\|v_n\|)&\le M^mE_m(n,k)
                         &&(1\le m\le n),\\
\frac{n}{\sum_j1/x_j}&\le\frac{n}{N_{n,k}}.
\end{aligned}
\end{equation}

In the last line the left side is defined to be zero if any $x_j=0$.
The constants are attained by the repeated-coordinate construction in
the proof of \mbox{Theorem~\ref{thm:majorization}}, and by the column maxima of $B_{n,k}$.

\end{corollary}

\begin{proof}

The elementary symmetric functions are increasing and
Schur-concave on the nonnegative orthant. Hold all but two coordinates fixed. Then $e_m(x)=c_0+c_1(x_i+x_j)+c_2x_ix_j$, where $c_0,c_1,c_2$ depend only on the remaining coordinates and $c_2\ge0$. Averaging the pair at
fixed sum increases $x_ix_j$, and hence $e_m$. The same is true of partial averaging, which makes the pair closer while preserving its sum. Majorization is characterized by finite sequences of such averaging steps and coordinate permutations \cite[4.A.1]{ref13}.
Apply \mbox{Theorem~\ref{thm:majorization}}
and the identity $\prod_j(1+zx_j)=\sum_m e_m(x)z^m$.
The product is the case $m=n$. The function
$G_\varepsilon(x)=\sum_j1/(x_j+\varepsilon)$ is decreasing and
Schur-convex for every $\varepsilon>0$. Apply the dual bound and let
$\varepsilon\downarrow0$ to get $\sum_j1/x_j\ge N_{n,k}$ for
positive $x$. If a coordinate is zero, the asserted
harmonic-mean inequality holds by its stated convention.
\end{proof}

The product constant also has a direct explanation.
Starting with the partition from \mbox{Theorem~\ref{thm:packing}}, split sets until there are exactly $k$ nonempty sets. This is possible because $k\le n$, and splitting preserves the load bound $M$. Within a set of
size $n_a$, the arithmetic--geometric mean inequality gives a product at most
$(M/n_a)^{n_a}$. Thus the total product is bounded by
$M^n\prod_a n_a^{-n_a}$. Strict convexity of $t\log t$ shows that
$\sum_a n_a\log n_a$ is minimized at balanced positive integer
sizes: transferring one unit from $c$ to $a$ decreases it whenever
$c\ge a+2$. This recovers $D_{n,k}$.

For $n=3,k=2$, we have $b_{3,2}=(1,1/2,1/2)$, so
\begin{equation}\label{eq:three-vector-example}
\prod_jx_j\le\frac14<\left(\frac23\right)^3,
\qquad e_2(x)\le\frac54<\frac43,
\qquad \frac3{\sum_j1/x_j}\le\frac35.
\end{equation}

The sum bound $\sum_jx_j\le2$ alone gives only $8/27$ for the
product and $4/3$ for $e_2$. More generally, when $k\nmid n$, the nonconstant balanced reciprocal profile strictly improves the Maclaurin bounds $\binom nm(k/n)^m$ based only on $\sum_jx_j\le k$, for $2\le m\le n$.

\subsection{Weighted products and entropy of partitions}\label{sec:weighted-products-and-entropy-of-partitions}

Equal weights lead to balanced cardinalities. For unequal weights, the
sharp constant is instead a finite optimization over the masses of the
partition sets. For a probability vector $w=(w_1,\ldots,w_n)$,
define its \emph{Shannon entropy} by $H(w)=-\sum_jw_j\log w_j$, with
$0\log0=0$. 
For strictly positive $w$ and $1\le k\le n$, put
\begin{equation}\label{eq:partition-entropy}
H_k^*(w)=\max_{\mathcal F}H(W_1,\ldots,W_k),
\qquad W_a=\sum_{j\in F_a}w_j,
\end{equation}
where $\mathcal F=(F_1,\ldots,F_k)$ runs over partitions of $[n]$
into $k$ nonempty sets. Equivalently, if $X$ has distribution $w$, this is the maximum of $H(f(X))$ over deterministic functions $f$ taking exactly $k$ values on the support of $X$. This optimization was studied in \cite{ref3}.

\begin{theorem}[weighted products]\label{thm:weighted-products}

Let $n,k$ be integers with
$1\le k\le n$, and let $v_1,\ldots,v_n$ be vectors in a real or
complex normed space with $1\le\dim\operatorname{span}\{v_1,\ldots,v_n\}\le k$.
Let $M$ be their coefficient-sum capacity, and let
$w=(w_1,\ldots,w_n)$ satisfy $w_j>0$ and $\sum_jw_j=1$. Then
\begin{equation}\label{eq:weighted-product}
\prod_j\|v_j\|^{w_j}
\le M\exp\big(H_k^*(w)-H(w)\big).
\end{equation}

The constant is attained among vector families of capacity $M$ whose span has dimension at most $k$. For every fixed permutation $\sigma$ of $[n]$, the exact maximum of
$\prod_{i=1}^n a_{i,\sigma(i)}^{w_i}$ over row-stochastic $n\times n$ matrices $A$ with $\operatorname{rank}A\le k$ is
$\exp\big(H_k^*(w)-H(w)\big)$.

\end{theorem}

\begin{proof}

Put $x_j=\|v_j\|/M$. Apply \mbox{Theorem~\ref{thm:packing}} and split sets as necessary to obtain $k$ nonempty sets, each with load at most one. If some $x_j=0$, the product is zero. Otherwise, in a set
$F_a$ of mass $W_a$, the weighted arithmetic--geometric mean inequality gives
\begin{equation}\label{eq:weighted-am-gm}
\sum_{j\in F_a}w_j\log\frac{x_j}{w_j/W_a}
\le W_a\log\left(\sum_{j\in F_a}x_j\right)\le0.
\end{equation}

Summing yields $\sum_jw_j\log x_j\le H(W)-H(w)$, which proves \eqref{eq:weighted-product}, since $H(W)\le H_k^*(w)$.

For an entropy-maximizing partition, take
$v_j=M(w_j/W_a)e_a$ when $j\in F_a$ in the supremum norm.
Each coordinate sum is $M$, so the capacity is exactly $M$, and
equality holds. For a row-stochastic matrix $A$ of rank at most $k$, apply \eqref{eq:weighted-product} to the reordered columns $v_i=Ae_{\sigma(i)}$ in the supremum norm. Their capacity is one, their span has dimension at most $k$, and $a_{i,\sigma(i)}\le\|v_i\|_\infty$. Hence $\prod_{i=1}^{n}a_{i,\sigma(i)}^{w_i}\le\prod_{i=1}^{n}\|v_i\|_\infty^{w_i}\le\exp\!\bigl(H_k^*(w)-H(w)\bigr)$.

For the matrix realization, give every row indexed by
$F_a$ the probability row with entries $w_j/W_a$ on $F_a$ and zero
elsewhere. The $k$ distinct rows have disjoint supports and are
independent. The resulting matrix has rank $k$, and its diagonal entries attain equality in \eqref{eq:weighted-product}.
A column permutation gives any prescribed generalized diagonal.
\end{proof}

For $w_j=1/n$, maximizing $H(W)$ is the same as minimizing
$\sum_a n_a\log n_a$, so \eqref{eq:weighted-product} becomes the $n$th root of the
product bound. With arbitrary weights, equal cardinalities need not be
optimal. For $w=(3/5,1/10,1/10,1/10,1/10)$ and $k=2$, one set
must have mass at least $3/5$. Entropy is maximized by putting the
largest weight alone, giving masses $3/5,2/5$ and set sizes one and
four. 

\section{Sharp matrix inequalities}\label{sec:matrix-inequalities}

Throughout this section $A$ is a real or complex $n\times n$ matrix,
$1\le k\le n$, and $\operatorname{rank}_{\mathbb F}A\le k$.
The absolute row and column sums are $\rho_i$ and $\gamma_j$, as
defined in Section~\ref{sec:absolute-column-maxima-and-rank-from-relative-diagonals}. The constants use $n=qk+s$, $0\le s<k$.

\subsection{Products along generalized diagonals}\label{sec:products-along-generalized-diagonals}

The sharp stochastic diagonal-product bound was conjectured in
\cite[Conjecture~4]{ref8} and proved, with its equality cases, in \cite{ref9}. The product bound in \eqref{eq:symmetric-function-bounds} gives the following inequality for real and complex matrices.

\begin{corollary}[sharp bound for generalized diagonal products]\label{cor:diagonal-products}

Let $n,k$ be integers with $1\le k\le n$, and let $A$ be a real or complex $n\times n$ matrix with $\operatorname{rank}A\le k$.
Then, for every $\sigma\in S_n$,
\begin{equation}\label{eq:diagonal-product}
\prod_{i=1}^n|a_{i,\sigma(i)}|
\le D_{n,k}\min\left\{\prod_i\rho_i,\prod_j\gamma_j\right\}.
\end{equation}

\end{corollary}

\begin{proof}

A zero row or column makes the left side zero. Otherwise divide
each row by its positive absolute sum, obtaining a matrix $\widehat A$
of the same rank whose column family has capacity one in the supremum norm. Its absolute column maxima
$p_j=p_j(\widehat A)$ satisfy
\begin{equation}\label{eq:normalized-product}
\prod_i|\widehat a_{i,\sigma(i)}|
\le\prod_jp_j\le D_{n,k}
\end{equation}
by \mbox{Corollary~\ref{cor:symmetric-functions}}. Restore the row factors. Apply the same argument to
$A^{\mathsf T}$ to obtain the column factors.
\end{proof}

The balanced stochastic matrix $B_{n,k}$ in \eqref{eq:balanced-matrix} attains \eqref{eq:diagonal-product} on the main diagonal, and both products of row and column sums are one. Thus the
constant is sharp even among doubly stochastic matrices.

For nonnegative $A$, inequality \eqref{eq:diagonal-product} and its full equality classification are proved in \cite[\mbox{Theorem~1.1(2)}]{ref9}. For complex $A$, the case
$k\mid n$ already follows from Fan--Hoffman \cite[\mbox{Theorem~1.3}]{ref4} and the arithmetic--geometric mean inequality, with $D_{n,k}=(k/n)^n$; the case
$k=n-1$ follows from Ostrowski's criterion \cite[Zusatz zu Satz~VI, p.~77]{ref14}, \cite[Satz~II with $\alpha=1$]{ref15}, with
$D_{n,n-1}=1/4$. \mbox{Corollary~\ref{cor:diagonal-products}} gives the sharp bound in the full
real and complex setting, without classifying its equality cases.

\subsection{The permanent of the entrywise modulus}\label{sec:the-permanent-of-the-entrywise-modulus}

The \emph{permanent} of an $n\times n$ matrix $A=(a_{ij})$ is
\[
\operatorname{per}A=\sum_{\sigma\in S_n}\prod_i a_{i,\sigma(i)}.
\]

The sharp stochastic permanent bound was conjectured in \cite[Conjecture~1]{ref8} and proved in \cite{ref10}. We obtain it here from the packing theorem, together with its
real and complex extension. Put
\begin{equation}\label{eq:permanent-constant}
C_{n,k}=
\left(\frac{q!}{q^q}\right)^{k-s}
\left(\frac{(q+1)!}{(q+1)^{q+1}}\right)^s.
\end{equation}

\begin{theorem}[sharp permanent bound]\label{thm:permanent}

Let $n,k$ be integers with $1\le k\le n$, and let $A$ be a real or complex $n\times n$ matrix with $\operatorname{rank}A\le k$.
Then
\begin{equation}\label{eq:permanent-bound}
|\operatorname{per}A|\le\operatorname{per}|A|
\le C_{n,k}\min\left\{\prod_i\rho_i,\prod_j\gamma_j\right\}.
\end{equation}

The rank hypothesis is on $A$; $|A|$ may have greater rank.
The balanced stochastic matrix $B_{n,k}$ attains the constant.

\end{theorem}

The proof uses induction on the size. Packing supplies a column whose
entries are all small. Expansion along that column reduces the problem
to smaller matrices, while a scalar optimization bounds the expansion
coefficients. The resulting factor is exactly the ratio of two successive
balanced-block constants.

\begin{proof}

The first inequality is the triangle inequality. A zero row
or column makes $\operatorname{per}|A|=0$, so assume all absolute
row sums are positive and divide each row by its sum. Rank is preserved.
It remains to prove $\operatorname{per}|A|\le C_{n,k}$ when every
absolute row sum equals one. Fix $k$ and induct on $n\ge k$.
For $n=k$, the permanent is a nonnegative subsum of the expansion of
$\prod_i\sum_j|a_{ij}|=1$, and $C_{k,k}=1$.

Suppose $n>k$ and set $h=\lceil n/k\rceil\ge2$.
\mbox{Corollary~\ref{cor:signed-sums}}, applied to the columns in the supremum norm, gives
a column $j_*$ whose absolute column maximum is at most
$1/\lceil n/r\rceil\le1/h$, where $r=\operatorname{rank}A\le k$.
Put $\beta_i=|a_{i,j_*}|$; every $\beta_i$ is at most $1/h$.

Let $A_i$ be the submatrix obtained by deleting row $i$ and column $j_*$ from \emph{$A$ itself, not $|A|$}. The surviving
row $\ell\ne i$ has absolute sum $1-\beta_\ell>0$. Dividing that row by
$1-\beta_\ell$ gives a matrix $\widetilde A_i$ with absolute row sums one. Deletion
cannot increase rank and invertible row scaling preserves rank, so
$\operatorname{rank}\widetilde A_i\le k$. Since $n-1\ge k$, induction gives
\begin{equation}\label{eq:minor-bound}
\operatorname{per}|A_i|
\le C_{n-1,k}\prod_{\ell\ne i}(1-\beta_\ell).
\end{equation}

No rank assumption has been applied to $|A_i|$. Expanding the
nonnegative permanent $\operatorname{per}|A|$ along column $j_*$
and using \eqref{eq:minor-bound} yields
\begin{equation}\label{eq:column-expansion}
\operatorname{per}|A|\le C_{n-1,k}\Psi(\beta),
\qquad \Psi(\beta)=\sum_i \beta_i\prod_{\ell\ne i}(1-\beta_\ell).
\end{equation}

The function $\Psi$ is affine in each coordinate separately. Replacing
coordinates one at a time by endpoints without decreasing $\Psi$ shows
that its maximum on $[0,1/h]^n$ occurs at a vertex. A vertex with
$t\ge1$ nonzero coordinates has value
$g_t=(t/h)(1-1/h)^{t-1}$; the all-zero vertex has value zero.
For positive integers $t$,
\begin{equation}\label{eq:vertex-ratio}
\frac{g_{t+1}}{g_t}=\frac{t+1}{t}\frac{h-1}{h}.
\end{equation}

This ratio exceeds one for $t<h-1$, equals one for $t=h-1$, and
is less than one for $t>h-1$. Since $2\le h\le n$, both maximizing
values $t=h-1$ and $t=h$ are available. Hence
\begin{equation}\label{eq:vertex-maximum}
\Psi(\beta)\le g_{h-1}=g_h=(1-1/h)^{h-1}.
\end{equation}

Let $f(t)=t!/t^t$. The balanced composition of $n$ into $k$
positive integer parts has largest part $h$. Reducing one largest part
by one gives the balanced composition of $n-1$. Therefore
\begin{equation}\label{eq:constant-recurrence}
\frac{C_{n,k}}{C_{n-1,k}}
=\frac{f(h)}{f(h-1)}
=\left(1-\frac1h\right)^{h-1}.
\end{equation}

Combining \eqref{eq:column-expansion}, \eqref{eq:vertex-maximum}, and \eqref{eq:constant-recurrence} gives
\begin{equation}\label{eq:induction-step}
\operatorname{per}|A|
\le C_{n-1,k}(1-1/h)^{h-1}=C_{n,k},
\end{equation}
which closes the induction. Undo the row scaling, then apply the same
result to $A^{\mathsf T}$, whose permanent and rank are unchanged,
to obtain both products in \eqref{eq:permanent-bound}. Each $J_t$ has rank one and permanent
$t!/t^t$; their balanced direct sum has permanent $C_{n,k}$ and
both products of row and column sums equal to one.
\end{proof}

This recovers the sharp stochastic permanent bound proved in \cite{ref10}, where its
equality cases are classified. \mbox{Theorem~\ref{thm:permanent}} establishes the sharp bound
for arbitrary real or complex
matrices and does not classify their equality cases. Marcus and Minc \cite[\mbox{Corollary~3.2}]{ref12} proved $|\operatorname{per}A|^2\le\frac1n\sum_{i=1}^{n}\alpha_i^{2n}$, where $\alpha_1,\ldots,\alpha_n$ are the singular values of $A$. For doubly stochastic $A$, they obtained $\operatorname{per}A\le\sqrt{\operatorname{rank}A/n}$ \cite[\mbox{Corollary~3.3}]{ref12}. For rank at most $k$, the sharp bound in \eqref{eq:permanent-bound} is $C_{n,k}$. The improvement can be substantial: when $n=2k$ and $\operatorname{rank}A=k$, \eqref{eq:permanent-bound} gives $\operatorname{per}A\le2^{-k}$, compared with $1/\sqrt2$ from the Marcus--Minc rank bound. More generally, \eqref{eq:permanent-bound} bounds $\operatorname{per}|A|$ in terms of the absolute row and column sums, with the rank condition imposed on $A$.

\subsection{Powers and sums of diagonal products}\label{sec:powers-and-sums-of-diagonal-products}

The preceding two bounds jointly control the entire vector of absolute
diagonal products. Write $D=D_{n,k}$, $C=C_{n,k}$, and
\begin{equation}\label{eq:diagonal-vector-parameters}
\begin{aligned}
Q&=\min\left\{\prod_i\rho_i,\prod_j\gamma_j\right\},
\qquad z_\sigma=\prod_i|a_{i,\sigma(i)}|,\\
m_0&=C/D=(q!)^{k-s}((q+1)!)^s.
\end{aligned}
\end{equation}

Thus $m_0$ is an integer. Set $z(A)=(z_\sigma)_{\sigma\in S_n}\in[0,\infty)^{n!}$. The vector $z(B_{n,k})$ has exactly $m_0$
nonzero coordinates, all equal to $D$: a permutation contributes if
and only if it preserves every block.
For $t\ge1$, let $|A|^{\circ t}$ denote the matrix obtained by taking
the $t$th power of each entry of $|A|$.

\begin{corollary}[majorization of absolute diagonal products]\label{cor:diagonal-majorization}

Let $n,k$ be integers with $1\le k\le n$, and let $A$ be a real or complex $n\times n$ matrix with $\operatorname{rank}A\le k$.
Then, for every coordinatewise nondecreasing Schur-convex function $\Phi$ on $[0,\infty)^{n!}$,
\begin{equation}\label{eq:diagonal-vector-majorization}
\Phi(z(A))\le\Phi\big(Qz(B_{n,k})\big).
\end{equation}

In particular, for $t\ge1$ and $1\le m\le n!$,
\begin{equation}\label{eq:powers-and-partial-sums}
\begin{aligned}
\operatorname{per}(|A|^{\circ t})
  &\le C D^{t-1}Q^t,\\
\sum_{j=1}^m z_j^\downarrow(A)
  &\le Q\min\{mD,C\}.
\end{aligned}
\end{equation}

All bounds are attained by $A=B_{n,k}$, for which $Q=1$.

\end{corollary}

\begin{proof}

If $Q=0$, all diagonal products vanish. Otherwise normalize
$y=z(A)/Q$. \mbox{Corollary~\ref{cor:diagonal-products}} and \mbox{Theorem~\ref{thm:permanent}} give
$0\le y_\sigma\le D$ and $\sum_\sigma y_\sigma\le C=m_0D$.
Increase coordinates, without exceeding $D$, until the total is $C$.
This is possible because $m_0\le n!$. The resulting vector is majorized
by $(D^{[m_0]},0^{[n!-m_0]})$: each decreasing prefix is bounded both
by its length times $D$ and by the total $C$. Monotonicity and
Schur-convexity prove \eqref{eq:diagonal-vector-majorization}. Take $\Phi(z)=\sum z_\sigma^t$ or
the sum of the $m$ largest coordinates to get \eqref{eq:powers-and-partial-sums}.
\end{proof}

No rank restriction on $|A|^{\circ t}$ is used. The range $t\ge1$
is essential to this conclusion: at $n=3,k=2,t=1/2$,
$\operatorname{per}(J_3^{\circ1/2})=2/\sqrt3>1$, whereas
$\operatorname{per}((J_1\oplus J_2)^{\circ1/2})=1$.

\subsection{Prescribed diagonals and minimum entrywise mass}\label{sec:prescribed-diagonals-and-minimum-entrywise-mass}

We next minimize the \emph{absolute entrywise mass} $\sum_{i,j}|a_{ij}|$
when the diagonal magnitudes are prescribed. The sharp answer is another
partition optimization; in this case each set contributes the square of
a sum of square roots.

For prescribed diagonal magnitudes $\delta_i>0$ and rank at most $k$,
the Fan--Hoffman inequality \eqref{eq:fan-hoffman}, together with Cauchy--Schwarz, gives
\[
\sum_{i,j}|a_{ij}|\ge\frac1k\left(\sum_i\sqrt{\delta_i}\right)^2.
\]
For unit diagonal magnitudes, this is the bound $n^2/k$. The following
theorem determines the exact minimum by retaining the partition constraint.

\begin{theorem}[prescribed-diagonal mass]\label{thm:minimum-mass}

For $\delta_1,\ldots,\delta_n>0$
and $1\le k\le n$, over either $\mathbb R$ or $\mathbb C$,
\begin{equation}\label{eq:minimum-mass}
\min_{\substack{\operatorname{rank}A\le k\\|a_{ii}|=\delta_i}}
      \sum_{i,j}|a_{ij}|
=\min_{\mathcal F}\sum_{F\in\mathcal F}
                 \left(\sum_{i\in F}\sqrt{\delta_i}\right)^2,
\end{equation}
where the right minimum is over partitions of $[n]$ into at most $k$
nonempty sets. It can equivalently be taken over exactly $k$ sets.

\end{theorem}

\begin{proof}

The positive diagonal guarantees $\rho_i>0$. By \mbox{Theorem~\ref{thm:packing-rank}},
the relative diagonal $t_i=\delta_i/\rho_i$ has a packing
$F_1,\ldots,F_r$ with $r\le k$. Cauchy--Schwarz within each set gives
\begin{equation}\label{eq:mass-cauchy-schwarz}
\left(\sum_{i\in F_a}\sqrt{\delta_i}\right)^2
=\left(\sum_{i\in F_a}\sqrt{\rho_i}\sqrt{t_i}\right)^2
\le\left(\sum_{i\in F_a}\rho_i\right)
     \left(\sum_{i\in F_a}t_i\right)
\le\sum_{i\in F_a}\rho_i.
\end{equation}

Summing proves the lower bound by the right side of \eqref{eq:minimum-mass}.
Conversely, for any partition $\mathcal F$, put on each $F\times F$
the block $u_Fu_F^{\mathsf T}$, where
$u_F=(\sqrt{\delta_i})_{i\in F}$, and put zero outside the blocks.
This nonnegative matrix has diagonal $\delta$, rank $|\mathcal F|$,
and exactly the prescribed mass on the right side of \eqref{eq:minimum-mass}.
Splitting a set with positive square-root sums $a,b$ replaces
$(a+b)^2$ by $a^2+b^2$, decreasing the objective. Thus a minimum
uses exactly $k$ sets.
\end{proof}

For $\delta_i=1$, the minimum is
\begin{equation}\label{eq:integer-mass}
\min_{n_1+\cdots+n_k=n}\sum_a n_a^2
=N_{n,k}=\frac{n^2}{k}+\frac{s(k-s)}k,
\end{equation}
where the sizes are positive integers. The minimum is attained by the direct sum of $k-s$ all-ones blocks of order $q$ and $s$ all-ones blocks of order $q+1$. For unit diagonal magnitudes, this refines the lower bound $\sum_{i,j}|a_{ij}|\ge n^2/k$ by the exact correction $s(k-s)/k$, which is positive precisely when $k\nmid n$. The analogous lower bound $\|A\|_F^2\ge N_{n,k}$ for the squared \emph{Frobenius norm} $\|A\|_F^2=\sum_{i,j}|a_{ij}|^2$ is false. For example,
\begin{equation}\label{eq:frobenius-counterexample}
A=\begin{pmatrix}
1&-1/2&-1/2\\-1/2&1&-1/2\\-1/2&-1/2&1
\end{pmatrix}
\end{equation}
has rank two (its eigenvalues are $0,3/2,3/2$), unit diagonal, and
$\|A\|_F^2=9/2<5=N_{3,2}$. Its absolute entrywise mass is six,
consistent with \eqref{eq:integer-mass}.

\section{Stochastic and doubly stochastic matrices}\label{sec:stochastic-matrices}

\subsection{Stochastic column maxima and attainable diagonals}\label{sec:stochastic-column-maxima-and-attainable-diagonals}

For row-stochastic matrices the column family has capacity one in the supremum norm. We record the
partition explicitly, since it is the input to every application in this
section.

\begin{corollary}[stochastic column maxima]\label{cor:stochastic-packing}

If a row-stochastic
$m\times n$ matrix has rank $r$ and column maxima $p_j=\max_i a_{ij}$,
then its column labels partition into $r$ nonempty sets with
\begin{equation}\label{eq:stochastic-packing}
\sum_{j\in F_a}p_j\le1\qquad(1\le a\le r).
\end{equation}

The same partition controls any choice of one entry from each column:
$\sum_{j\in F_a}a_{i_jj}\le1$ for arbitrary row indices $i_j$.
Transposition gives the corresponding row-maximum partition for a
column-stochastic matrix.

\end{corollary}

\begin{proof}

This is \mbox{Corollary~\ref{cor:column-packing}} with $R(A)=1$. The chosen entries
are bounded by their column maxima.
\end{proof}

\mbox{Corollary~\ref{cor:signed-sums}} gives $\min_jp_j\le1/\lceil n/r\rceil$.
For square matrices this contains the diagonal-entry bound of \cite[\mbox{Theorem~3.1}]{ref10}.
Conversely, that theorem yields the column-maximum bound, even for
rectangular matrices, by the row selection used after \eqref{eq:fan-hoffman}. By transposition
it extends \cite[\mbox{Corollary~3.3}]{ref10} from doubly stochastic to all square
column-stochastic matrices: some row has every entry at most
$1/\lceil n/r\rceil$.

\mbox{Theorem~\ref{thm:profiles}} characterizes which column-maximum profiles are attainable.
For prescribed diagonals, the condition $\sum_jx_j\ge1$ is unnecessary except at rank one.

\begin{theorem}[attainable stochastic diagonals]\label{thm:stochastic-diagonals}

Let $n\ge2$,
$1\le k\le n$, and $d\in[0,1]^n$. If $k\ge2$, then $d$ is
the diagonal of a row-stochastic $n\times n$ matrix of rank at most
$k$ if and only if $P(d)\le k$. If $k=1$, the attainable diagonals
are exactly the probability vectors, namely those with $\sum_i d_i=1$.
The same statements hold for any fixed generalized diagonal.

\end{theorem}

\begin{proof}

A diagonal is dominated, coordinate by coordinate, by the
column maxima, so \eqref{eq:stochastic-packing} proves necessity for $k\ge2$. For sufficiency,
take a packing of the labels into at most $k$ sets. If it has fewer
than two sets, split it into two nonempty sets; when $d=0$, start with
any such split. This is possible because $n,k\ge2$.

For each resulting set $F_a$, form a probability row whose entries on
$F_a$ are $d_j$, placing its deficit $1-\sum_{j\in F_a}d_j$ in
one column belonging to another set, and zero elsewhere. Give this row
to every row index in $F_a$. The matrix has at most $k$ distinct rows,
hence rank at most $k$, and its diagonal is exactly $d$. The deficit
cannot change a diagonal entry because it is placed outside $F_a$.

A rank-one row-stochastic matrix has identical rows: its rows are
proportional, and their sums are all one. Its diagonal therefore lists
one probability row. Conversely, identical rows equal to $d$ realize
every probability vector. Column permutation gives the last assertion.
\end{proof}

For square row- or column-stochastic matrices of rank at most $k$,
\mbox{Corollary~\ref{cor:diagonal-products}} and \mbox{Theorem~\ref{thm:permanent}} give the sharp maxima $D_{n,k}$ and
$C_{n,k}$ for a fixed diagonal product and the permanent. Their full
stochastic equality classifications remain those of \cite{ref9,ref10}. The diagonal
characterization above concerns row-stochastic matrices; it does not
assert a characterization for doubly stochastic matrices.

\subsection{Doubly stochastic entropy, support, and power sums}\label{sec:doubly-stochastic-entropy-support-and-power-sums}

Column sums provide an additional constraint: each column now sums to
one. This converts bounds on the column maxima into bounds on all entries.
For $\alpha>0$, consider the entrywise power sum $\sum_{i,j}a_{ij}^{\alpha}$.
Write
\begin{equation}\label{eq:stochastic-constants}
\begin{aligned}
T_{n,k}(\alpha)&=(k-s)q^{2-\alpha}+s(q+1)^{2-\alpha},\\
L_{n,k}&=(k-s)q\log q+s(q+1)\log(q+1),
\end{aligned}
\end{equation}
with $n=qk+s$, $0\le s<k$, and recall $N_{n,k}$ from \eqref{eq:profile-constants}.
The \emph{support size} is the number of positive entries.

\begin{theorem}[entropy, support, and power sums]\label{thm:stochastic-bounds}

If $A$ is an $n\times n$ doubly stochastic matrix
and $1\le k\le n$ is an integer with $\operatorname{rank}A\le k$, then
\begin{equation}\label{eq:stochastic-bounds}
\begin{aligned}
|\{(i,j):a_{ij}>0\}|&\ge N_{n,k},\\
\sum_{i,j}a_{ij}^\alpha&\ge T_{n,k}(\alpha)
                                      &&(0<\alpha<1),\\
-\sum_{i,j}a_{ij}\log a_{ij}&\ge L_{n,k},\\
\sum_{i,j}a_{ij}^\alpha&\le T_{n,k}(\alpha)
                                      &&(1<\alpha\le2).
\end{aligned}
\end{equation}

Here $0\log0=0$. At $\alpha=1$, the power sum equals $n$.
All bounds are attained by $B_{n,k}$. They also hold with $A=|Z|$
when $Z$ is real or complex, $\operatorname{rank}Z\le k$, and
$|Z|$ is doubly stochastic, regardless of the rank of $|Z|.$

\end{theorem}

The support and entropy bounds are limiting forms of the power-sum
inequalities. As $\alpha$ decreases to zero, the power sum tends to the
number of positive entries, while $T_{n,k}(\alpha)$ tends to $N_{n,k}$.
At $\alpha=1$, both sides equal $n$. Subtracting $n$, dividing by
$\alpha-1$, and taking the limit gives the entropy bound, since
\[
\left.\frac{d}{d\alpha}\sum_{i,j}a_{ij}^{\alpha}\right|_{\alpha=1}
=\sum_{i,j}a_{ij}\log a_{ij},
\qquad T_{n,k}'(1)=-L_{n,k}.
\]

\begin{proof}

Let $p_j=\max_i a_{ij}$. \mbox{Corollary~\ref{cor:stochastic-packing}} gives $P(p)\le\operatorname{rank}A\le k$, and every $p_j$ is positive because its column sum is one. For $1<\alpha\le2$,
\begin{equation}\label{eq:power-sum-proof}
\sum_{i,j}a_{ij}^\alpha
\le\sum_j p_j^{\alpha-1}\sum_i a_{ij}
=\sum_jp_j^{\alpha-1}
\le\sum_j(b_{n,k})_j^{\alpha-1}=T_{n,k}(\alpha).
\end{equation}

For $1<\alpha\le2$, the power $t^{\alpha-1}$ is increasing and concave, so $x\mapsto\sum_jx_j^{\alpha-1}$ is coordinatewise nondecreasing and Schur-concave. Here we use that a sum of the same concave function over the coordinates is Schur-concave. The final inequality in \eqref{eq:power-sum-proof} therefore follows from \mbox{Theorem~\ref{thm:majorization}}.
For $0<\alpha<1$, the pointwise inequality reverses on positive entries. The power $t^{\alpha-1}$ is decreasing and convex, so the corresponding sum is coordinatewise nonincreasing and Schur-convex on the positive orthant. The dual part of \mbox{Theorem~\ref{thm:majorization}}, in its form for positive vectors, reverses the final inequality as well, giving the bound for $0<\alpha<1$ in \eqref{eq:stochastic-bounds}. Zero entries contribute zero
to the power sum and are omitted in this pointwise comparison.

For entropy, $a_{ij}\le p_j$ on positive entries gives
\begin{equation}\label{eq:entropy-proof}
-\sum_{i,j}a_{ij}\log a_{ij}
\ge-\sum_j\log p_j
\ge-\log D_{n,k}=L_{n,k},
\end{equation}
using the column sums and \mbox{Corollary~\ref{cor:symmetric-functions}}. A column of total one and maximum
$p_j$ needs at least $1/p_j$ positive entries. Summing and using the
reciprocal bound in \mbox{Corollary~\ref{cor:symmetric-functions}} gives the support inequality.

In $B_{n,k}$, a block of size $t$ has $t^2$ entries equal to $1/t$.
Its contributions to a power sum, entropy, and support are respectively
$t^{2-\alpha}$, $t\log t$, and $t^2$. These give equality throughout.
For $A=|Z|$, \mbox{Corollary~\ref{cor:column-packing}} applied to $Z$ gives the same packing
of the column maxima into sets of load at most one. The remainder of the proof is unchanged.
\end{proof}

At $\alpha=2$, \eqref{eq:stochastic-bounds} reads $\|A\|_F^2\le k$. This case also has a short proof using singular values, which applies to the modulus extension.
Indeed, if $A=|Z|$ is doubly stochastic and $\operatorname{rank}Z\le k$,
the unit absolute row and column sums of $Z$, together with
Cauchy--Schwarz, imply that every singular value of $Z$ is at most one.
Consequently,
\[
\|A\|_F^2=\|Z\|_F^2\le\operatorname{rank}Z\le k.
\]

The entropy and support bounds retain
the integer sizes that the coarser estimates
$L_{n,k}\ge n\log(n/k)$ and $N_{n,k}\ge n^2/k$ discard.

Let $A$ be a $5\times5$ doubly stochastic matrix of rank at most two, and let $H(A_{i\cdot})$ denote the entropy of row $i$, viewed as a probability vector. \mbox{Theorem~\ref{thm:stochastic-bounds}} gives the following bounds, with entropy expressed as an average over rows:
\begin{equation}\label{eq:five-by-five-example}
\frac15\sum_i H(A_{i\cdot})
\ge\frac{2\log2+3\log3}{5},
\qquad
\sum_{i,j}a_{ij}^{3/2}\le\sqrt2+\sqrt3.
\end{equation}

Both inequalities are attained by $J_2\oplus J_3$, which has $13$ nonzero entries.

The column-sum assumption is essential: identical rows concentrated
in one column give a rank-one row-stochastic matrix with row entropy zero
and only $n$ positive entries.

\subsection{Information bounds with prescribed marginals}\label{sec:information-bounds-with-prescribed-marginals}

Let $\Pi=(\pi_{ij})$ be the $m\times n$ joint probability matrix of finite
random variables $X,Y$, with $m$ input labels and $n$ output labels. Delete
labels of probability zero, so the marginals
$\mu_i=\sum_j\pi_{ij}$ and $\nu_j=\sum_i\pi_{ij}$ are positive.
The \emph{mutual information} of $X$ and $Y$ is
\begin{equation}\label{eq:mutual-information}
I(X;Y)=\sum_{i,j:\pi_{ij}>0}
\pi_{ij}\log\frac{\pi_{ij}}{\mu_i\nu_j}.
\end{equation}

Riazanov and Vyalyi \cite[\mbox{Theorem~4.1}]{ref17} proved
\[
I(X;Y)\le\log\operatorname{rank}\Pi.
\]
\mbox{Theorem~\ref{thm:information}} refines this bound by incorporating the marginals.

The entropy optimization $H_k^*$ was defined in \eqref{eq:partition-entropy}. It measures the largest information that could be retained by recording only which set of a partition into $k$ sets contains the label.

\begin{theorem}[marginal-sensitive information bound]\label{thm:information}

If
$\operatorname{rank}\Pi\le k\le\min\{m,n\}$, then
\begin{equation}\label{eq:information-bound}
I(X;Y)\le\min\{H_k^*(\mu),H_k^*(\nu)\}\le\log k.
\end{equation}

Each one-marginal bound is sharp when the other marginal and its alphabet
may be chosen. With both marginals prescribed, \eqref{eq:information-bound} is a bound;
attainment is not asserted in general.

\end{theorem}

\begin{proof}

The row-stochastic matrix $A=(a_{ij})$, with
$a_{ij}=\pi_{ij}/\mu_i$, records the conditional distribution of $Y$
given $X$. It is called the channel from $X$ to $Y$ and has the same
rank as $\Pi$. Its column maxima $p_j$ are positive and
pack into at most $k$ sets; split to exactly $k$ nonempty sets.
Since $\nu_j=\sum_i\mu_i a_{ij}$, \eqref{eq:mutual-information} gives
\begin{equation}\label{eq:information-proof}
\begin{aligned}
I(X;Y)
&=H(\nu)+\sum_{i,j:a_{ij}>0}\mu_i a_{ij}\log a_{ij}\\
&\le H(\nu)+\sum_j\nu_j\log p_j\\
&\le H_k^*(\nu).
\end{aligned}
\end{equation}

The last step is \eqref{eq:weighted-am-gm} with weights $\nu_j$, applied within the
actual packing sets: their masses $W_a=\sum_{j\in F_a}\nu_j$
give $\sum_j\nu_j\log p_j\le H(W)-H(\nu)$.
Apply the same argument to $\Pi^{\mathsf T}$ for the other marginal.
The entropy of a probability vector with $k$ entries is at most
$\log k$, by concavity of $-x\log x$.

For sharpness with $\nu$ fixed, choose an entropy-maximizing partition
and let $X$ be its set index, with probabilities $W_a$. Conditional on
$X=a$, choose $Y=j\in F_a$ with probability $\nu_j/W_a$.
The output marginal is $\nu$, the channel has rank $k$ because its
rows have disjoint nonempty supports, and $X$ is determined by $Y$.
Direct substitution into \eqref{eq:mutual-information} gives $I(X;Y)=H(W)=H_k^*(\nu)$.
Transposition proves the analogous assertion for $\mu$.
\end{proof}

For uniform input on $m$ labels, balanced set sizes maximize \eqref{eq:partition-entropy}.
Consequently, writing $m=qk+s$ with $0\le s<k$,
\begin{equation}\label{eq:uniform-input}
I(X;Y)\le\log m-\frac{L_{m,k}}m
=H\big((q/m)^{[k-s]},((q+1)/m)^{[s]}\big).
\end{equation}

The right side is strictly below $\log k$ when $0<s<k$.
This refinement requires only a uniform input marginal; the output
need not be uniform. A deterministic map onto the balanced partition
sets attains it. If both marginals are uniform on $m$ labels,
$\Pi=B_{m,k}/m$ attains it. At $m=5,k=2$ the value is
$H(2/5,3/5)<\log2$, continuing the example in \eqref{eq:five-by-five-example}.

\begin{remark}[sketch of an alternative proof by row elimination]

The row-elimination
argument of Riazanov and Vyalyi \cite{ref17} also yields the marginal refinement
in \eqref{eq:information-bound}. Whenever more than $k$ nonzero rows remain, choose a nontrivial real
dependence $\sum_i c_i\pi_{i\cdot}=0$, and replace row $i$ by
$(1+\varepsilon c_i)\pi_{i\cdot}$, restricting $\varepsilon$ so that
every factor is nonnegative. This preserves the column marginal and the
conditional distribution in each surviving row. Mutual information is
therefore affine in $\varepsilon$. The coefficients $c_i$ have both
signs, so either direction reaches a value at which a row vanishes.
Choose a direction in which information does not decrease. Row scaling
and deletion cannot increase rank, so repetition leaves at most $k$
nonzero rows.

Viewed as a channel from the fixed output marginal to these row labels,
mutual information is convex in the channel: the joint law and the product
of its marginals depend linearly on that channel when its input marginal
is fixed, and the function $(a,b)\mapsto a\log(a/b)$ is jointly convex.
Every channel is a convex combination of deterministic channels, so one
of them has at least as much information.

A deterministic channel partitions the output labels into at most $k$
nonempty sets. Refining such a partition to exactly $k$ sets cannot decrease
its entropy. This gives $I(X;Y)\le H_k^*(\nu)$; transposition gives
$I(X;Y)\le H_k^*(\mu)$.

\end{remark}

The packing proof also gives a modulus extension: \eqref{eq:information-bound} holds if $\Pi=|Z|$ for a
real or complex matrix $Z$ with rank at most $k$. Normalize the rows
of $Z$ by $\mu_i$ and apply \mbox{Corollary~\ref{cor:column-packing}} to its absolute column maxima;
then \eqref{eq:information-proof} applies verbatim. No bound on $\operatorname{rank}|Z|$
is required.

\subsection{Limits of balanced-block extremality}\label{sec:limits-of-balanced-block-extremality}

The balanced stochastic matrix $B_{n,k}$ attains all the bounds in \mbox{Theorem~\ref{thm:stochastic-bounds}}, but this does not
make it an extremizer for every stochastic objective. Already the cubic
power sum distinguishes two rank-two doubly stochastic matrices of order four:
\begin{equation}\label{eq:cubic-counterexample}
\sum_{i,j}(J_2\oplus J_2)_{ij}^3=1,
\qquad
\sum_{i,j}(J_1\oplus J_3)_{ij}^3=1+\frac13=\frac43.
\end{equation}

Thus the balanced stochastic matrix does not maximize the cubic power sum.
The packing proof explains its own range: in \eqref{eq:power-sum-proof}, the function of a
column maximum is $p^{\alpha-1}$, which is concave precisely for
$1<\alpha\le2$ and becomes convex above two. Optimizing general
convex entrywise functions and treating all exponents above two calls
for an additional reduction. Those questions, together with general
divergences, are reserved for a separate treatment.

\section*{Acknowledgments}
The proofs in this paper were developed by OpenAI's GPT models (Sol and Astra) and Anthropic's Claude Fable models under the author's guidance. The author has reviewed the resulting proof arguments. The author takes full responsibility for the contents of this paper.

\end{document}